\ifdefined\pdfinfoomitdate\pdfinfoomitdate=1\fi
\ifdefined\pdftrailerid\pdftrailerid{}\fi

\documentclass[11pt,reqno]{amsart}
\usepackage[T1]{fontenc}
\usepackage{lmodern}
\usepackage[letterpaper,textwidth=6.25in,textheight=8.85in,
  centering,headsep=16pt]{geometry}
\usepackage{amsmath,amssymb,amsthm,mathtools}
\usepackage[expansion=false]{microtype}
\usepackage{enumitem,needspace}
\usepackage[hyphens]{url}
\usepackage{hyperref}
\hypersetup{unicode=true,hidelinks,bookmarksnumbered=true,pdfdisplaydoctitle=true,
  pdfauthor={Lin Zhang, Wei Zhang},
  pdftitle={Bourgain's conjecture for the two-torus via Vojta's height inequality},
  pdfsubject={Uniform bounds for all finite moments of eigenfunctions on the standard flat two-torus},
  pdfkeywords={lattice circles, eigenfunctions, Vojta inequality, entropy}}
\usepackage{bookmark}
\setlist{leftmargin=*,topsep=5pt,itemsep=3pt,parsep=0pt}
\numberwithin{equation}{section}

\newtheorem{mainthm}{Theorem}

\newtheorem{theorem}{Theorem}[section]
\newtheorem{proposition}[theorem]{Proposition}
\newtheorem{lemma}[theorem]{Lemma}
\theoremstyle{definition}
\newtheorem{heightthm}{Theorem}

\theoremstyle{remark}
\newtheorem{remark}[theorem]{Remark}
\newcommand{\T}{\mathbb T}
\newcommand{\Z}{\mathbb Z}
\newcommand{\Q}{\mathbb Q}
\newcommand{\K}{\mathbb Q(i)}
\newcommand{\qa}{\overline{\mathbb Q}}
\newcommand{\R}{\mathbb R}
\newcommand{\C}{\mathbb C}
\newcommand{\PP}{\mathbb P}
\newcommand{\E}{\mathbb E}
\newcommand{\Bf}{\mathcal B}
\newcommand{\Lf}{\mathcal L}
\newcommand{\Cf}{\mathcal C}
\newcommand{\Ff}{\mathcal F}
\newcommand{\HH}{\mathsf H}
\newcommand{\II}{\mathsf I}
\newcommand{\Prb}{\mathbf P}
\newcommand{\one}{\mathbf 1}
\newcommand{\eps}{\varepsilon}
\newcommand{\val}{\operatorname{ord}}
\newcommand{\Supp}{\operatorname{Supp}}
\newcommand{\Div}{\operatorname{div}}
\newcommand{\disc}{\operatorname{Disc}}
\newcommand{\trdeg}{\operatorname{trdeg}}
\newcommand{\Span}{\operatorname{span}}
\newcommand{\acl}{\operatorname{acl}}
\newcommand{\dd}{\mathrm d}
\newcommand{\dl}{\dd\log}
\newcommand{\Ht}{\mathcal H}

\newcommand{\norm}[1]{\lVert #1\rVert}

\title[Bourgain's conjecture for the two-torus]{\large Bourgain's conjecture for the two-torus\\
via Vojta's height inequality}
\author{Lin Zhang}
\author{Wei Zhang}
\date{December 13, 2026}

\begin{document}
\begin{abstract}
For every $1\le p<\infty$ we prove the estimate
$\|F\|_p\le C_p\|F\|_2$ for all Laplace eigenfunctions $F$ on the
standard flat two-torus, with $C_p$ independent of the eigenvalue.
This proves Bourgain's conjecture for arbitrary complex Fourier
coefficients. We apply the empty-boundary case of Vojta's height
inequality proved by OpenAI to obtain a finite covering theorem for
nondegenerate zero sums on a lattice circle. The hypotheses on prime
support involve only ratios among all but two of the summands.
We prove the covering theorem by comparing logarithmic differentials
on fiber powers. To pass from the cover to the moment estimate,
we select valuation thresholds by a penalized entropy argument and
use orthogonality in the sum of the two free summands.
\end{abstract}
\makeatletter
\begingroup
\let\uppercasenonmath\@gobble
\def\@setauthors{\par\vskip 1.2em
  \begingroup\author@andify\authors
  \centerline{\normalsize\normalfont\authors}\par\endgroup}
\maketitle
\markboth{Lin Zhang and Wei Zhang}{\shorttitle}
\endgroup
\makeatother

\section{Introduction}\label{sec:intro}

Let $P_n$ consist of the lattice points on the circle $|x|^2=n$.
Suppose $P_n$ is nonempty. Among trigonometric polynomials
with spectrum in $P_n$ and $L^2$ norm one, how large can the $L^p$ norm
be? For $p=\infty$ the maximum is $|P_n|^{1/2}$ by Cauchy--Schwarz,
with equality at the origin for equal coefficients. Bourgain conjectured
that for each finite $p$ the maximum is bounded independently of $n$
\cite[(0.7)]{Bourgain}.

Give $\T^2=\R^2/\Z^2$ Haar probability measure. Write
\[
 P_n=\{x\in\Z^2:|x|^2=n\},\qquad
 F_a(t)=\sum_{x\in P_n}a_x\exp(2\pi i\, x\cdot t).
\]
These are the eigenfunctions of $-\Delta$ of eigenvalue $4\pi^2 n$.

\pdfbookmark[2]{Theorem A. Uniform bounds on the two-torus}{main-result}
\begin{mainthm}[Uniform bounds on the two-torus]\label{thm:main}
For every $1\le p<\infty$ there is a constant
$C_p$ such that, for every integer $n\ge1$ and all $a\in\C^{P_n}$,
\begin{equation}\label{eq:main}
 \norm{F_a}_{L^p(\T^2)}
 \le C_p\left(\sum_{x\in P_n}|a_x|^2\right)^{1/2}.
\end{equation}
\end{mainthm}

By Parseval the coefficient norm in \eqref{eq:main} equals
$\norm{F_a}_2$. For $n=0$ the assertion holds with constant one.

We use the empty-boundary case of the height inequality in OpenAI's
preprint~\cite[Theorem A]{OpenAI}. Vojta formulated the general
inequality in~\cite[Conjecture 2.3]{Vojta}. For a number field
$E$ write $d(E)=\log|\disc E|/[E:\Q]$. We use absolute logarithmic heights.

\pdfbookmark[2]{Theorem V0. OpenAI's height inequality}{height-input}
\begin{heightthm}[OpenAI, empty boundary]\label{thm:v}
Let $X$ be a smooth geometrically integral projective variety over a
number field $K$, and $A$ an ample line bundle on $X$. For every
integer $d\ge1$ and every $\eps>0$ there are a proper closed subset
$Z\subsetneq X$ and a constant $C$ such that
\begin{equation}\label{eq:v}
 h_{K_X}(P)\le d(K(P))+\eps h_A(P)+C
\end{equation}
for all $P\in X(\qa)\setminus Z$ with $[K(P):K]\le d$.
Here $K_X$ is the canonical bundle.
\end{heightthm}

\begin{proof}[Deduction from {\cite[Theorem A]{OpenAI}}]
Take the boundary divisor to be empty. Then the truncated counting
function vanishes and the log canonical bundle is $K_X$. A projective
variety is proper and an ample line bundle is big. For real $\eps>0$
one may apply the cited theorem with a smaller positive rational
parameter, since $h_A$ is bounded below. The resulting bounded error
is absorbed into $C$.
\end{proof}

\subsection{Two summands}
Identify $(u,v)$ with $u+iv$. For $s\ne0$ there are at most two
ordered representations $s=x+y$ with $x,y\in P_n$, since
$2x\cdot s=|s|^2$. This proves the uniform fourth moment estimate.
At higher moments we will again use a pair with prescribed sum.
The difficulty is to find a second constraint which still allows
the two summands to vary.

Call a tuple $\mathbf x=(x_1,\ldots,x_m)$ \emph{nondegenerate} if
$\sum_i x_i=0$ and no nonempty proper subsum vanishes.
Set $d(x,y)=h(x/y)$ for $x,y\in P_n$, $n\ge1$, and write
$\Ht(\mathbf x)=\max_{i,j} d(x_i,x_j)$. For $z\in\K^\times$,
let $\Supp(z)$ consist of the rational primes below prime ideals
of $\Z[i]$ at which $z$ has nonzero valuation. Put
$w(S)=\sum_{p\in S}\log p$ for a finite set of rational primes $S$.

\pdfbookmark[2]{Theorem B. A cover with two free summands}{cover-result}
\begin{mainthm}[A cover with two free summands]\label{thm:cover}
Fix an integer $m\ge6$, real numbers $0<c<C$,
and positive sequences $(A_s)_{s\ge1}$ and $(\eta_s)_{s\ge1}$ with
$\eta_s\to0$. There is an integer $K_*$ depending only on these data
with the following property.

Let $n\ge1$, $H\ge1$, and let $S_s$ be finite sets of rational
primes with $w(S_s)\le A_sH$. Consider the nondegenerate tuples
$\mathbf x\in P_n^m$ satisfying
\begin{equation}\label{eq:pool}
 cH\le\Ht(\mathbf x)\le CH,\qquad
 w\left(\left(\bigcup_{j=3}^m\Supp(x_j/x_3)\right)
              \setminus S_s\right)\le\eta_s H\quad(s\ge1).
\end{equation}
These tuples can be covered by at most $K_*$ conditions of the form
\begin{equation}\label{eq:cover}
 \sum_{j=3}^m c_j x_j\in\mathcal V(x_1,x_2).
\end{equation}
In each condition $c_3,\ldots,c_m\in\qa$ are not all equal. For every
ordered pair $(x,y)\in P_n^2$ we have
\begin{equation}\label{eq:fibercap}
 \#\mathcal V(x,y)\le \Delta_m,\qquad
 \Delta_m=\binom{2m-6}{m-3}.
\end{equation}
More precisely, each condition admits a single polynomial
$Q(T,Y)\in\qa[T,Y]$ of degree $1\le D\le\Delta_m$ in $Y$.
Writing $q_D(T)$ for its leading coefficient in $Y$, we may take
\begin{equation}\label{eq:polyfiber}
 \mathcal V(x,y)=\{-(x+y)v:v\in\qa,\ Q(x/y,v)=0\}
\end{equation}
when $x+y\ne0$ and $q_D(x/y)\ne0$, and the empty set otherwise.
\end{mainthm}

The coefficients and polynomials may depend on $n,H$ and the sets
$S_s$. The same list must work for every tuple satisfying \eqref{eq:pool}.
For $m=6,8,10,12$ the respective fiber bounds are $20$, $252$, $3432$
and $48\,620$. The proof gives no explicit bound on the number $K_*$
of conditions.

There is no restriction on the growth of $A_s$.
The union in \eqref{eq:pool} omits both
$x_1/x_3$ and $x_2/x_3$. To see why this is possible, put
$r=x_1/x_2$ and $z_j=x_j/x_3$ for $j\ge3$. We have
\[
 \left(\sum_{j=3}^m z_j\right)\left(\sum_{j=3}^m z_j^{-1}\right)
       =2+r+r^{-1},\qquad
 \Supp(r)\subseteq\bigcup_{j=3}^m\Supp(z_j).
\]
The equality follows by conjugation on the circle. The inclusion
uses the minimum valuation principle at a Gaussian prime and at its
conjugate. Thus the common factor in the two free summands disappears
from both the equation and the support condition.

\subsection{Moments and weights}
For $m=2k$, taking all coefficients equal to one in
\eqref{eq:main} gives
\[
 \#\{(x_1,\ldots,x_{2k})\in P_n^{2k}:
          x_1+\cdots+x_k=x_{k+1}+\cdots+x_{2k}\}
 \le C_{2k}^{2k}|P_n|^k .
\]
Xie and Zhang \cite[Theorems 1.1 and 1.2]{XZ} obtain this bound for
$k=3$ and a weak $L^6$ estimate for arbitrary coefficients, which
implies the strong estimates for $p<6$. In the induction below we
start with the elementary fourth moment estimate.

The following example explains the need to select the primes in
\eqref{eq:pool} according to the weights.
Suppose $n$ is the product of $r$ distinct primes $p\equiv1\bmod4$
with $\log p\in[u,2u]$. Write $p=\pi_p\bar\pi_p$ in $\Z[i]$.
Form $x$ by choosing independently one factor above each $p$, taking
$\pi_p$ with probability $r^{-1/2}$ and $\bar\pi_p$ otherwise.
Let $|a_x|^2$ be the probability of the resulting product $x$. For two
independent points the expected number of differing choices is
$2\sqrt r(1-r^{-1/2})$. By \eqref{eq:distance} their expected distance
is of order $u\sqrt r$ as $r$ grows, whereas the set of all the
primes has weight at least $ur$. Thus the full prime set can cost
much more than the height scale of the points carrying the mass.

\subsection{Outline of the proof}
We prove Theorem~\ref{thm:main} from Theorem~\ref{thm:cover} in
Sections~\ref{sec:local}--\ref{sec:analytic}. Suppose the $m$-th moment
estimate fails and choose maximizing coefficients on a sequence of
circles. A second variation puts a fixed proportion of the moment on
tuples with comparable height diameters. We record some of the
thresholds on the prime valuations. A threshold met at one position
must be met at another. The entropy calculation counts a threshold
at least twice, exactly the multiplicity allowed by the square norm
of the coefficients. When only two positions meet the threshold, we
leave that pair free in Theorem~\ref{thm:cover}. Interpolation between
orthogonality for the pair and the extremal moment bound gives a
strict gain. The choice of thresholds makes the cost of the remaining
primes small enough for \eqref{eq:pool}.

We prove Theorem~\ref{thm:cover} in Sections~\ref{sec:fields}--\ref{sec:rigidity}.
If the covering numbers are unbounded, a generic tuple avoids every
bounded family of conditions. Take $N$ copies over the same data.
The common primes contribute at most $A_sH$ to the logarithmic root
discriminant, while the primes outside the set cost at most
$N\eta_sH$. After division by $N$, one can make both errors small
by choosing $s$ first and $N$ second. Applied on a root cover,
Theorem~\ref{thm:v} then forces the coefficients of relative logarithmic
differentials to have height $o(H)$. The circle identity splits into
an identity of Laurent polynomials. Its factorization and a finite
projective multiplication map give \eqref{eq:cover}.

\setcounter{tocdepth}{1}
\subsection*{Formalization}
A \href{https://github.com/lzhangbv/math/tree/c553453798aade0af713b2ccd3cbf4e887d8a0d7/lean}{Lean~4 formalization}
establishes Theorems~\ref{thm:main} and~\ref{thm:cover} and the
corresponding estimate for classical Laplace eigenfunctions.
Some arguments differ from those given here. In particular, the
formal proof uses the bounded-degree logarithmic Jacobian estimate
from OpenAI's proof of Vojta's inequality and a valuation argument
for iterated derivatives. The proof in Sections~\ref{sec:height}--\ref{sec:rigidity}
uses Theorem~\ref{thm:v} on a root cover and a finite projective
multiplication map. The source and verification instructions are
available at \url{https://github.com/lzhangbv/math}.

\tableofcontents

\section{Heights and lattice circles}\label{sec:criterion}
All logarithms are natural. We count ordered tuples. An estimate with
subscripted parameters is uniform in the other data under discussion.
In a contradiction sequence, $o(1)$ refers to the indicated limit.

For $\alpha\in\qa$ write $h(\alpha)=h([1:\alpha])$. In a number field
$E$ containing $\alpha$ this is
\[
 h(\alpha)=\frac1{[E:\Q]}\sum_v [E_v:\Q_v]\log\max(1,|\alpha|_v),
\]
using the absolute values extending the standard ones on $\Q$.
Here $\Q_v$ means the completion at the place below $v$.
We use the product formula, $h(\alpha^{-1})=h(\alpha)$ for $\alpha\ne0$,
$h(\alpha\beta)\le h(\alpha)+h(\beta)$, and
$h(\sum_{\nu=1}^s\alpha_\nu)\le\log s+\sum_\nu h(\alpha_\nu)$.
We will also use the bound
\begin{equation}\label{eq:root}
 h(\alpha)\le h([a_0:\cdots:a_D])+\log(2D)
 \quad\text{if }\ \sum_{j=0}^D a_j\alpha^j=0,\quad D\ge1,\quad a_D\ne0.
\end{equation}
Indeed, at each place where $|\alpha|_v>1$, divide the equation by
$a_D\alpha^{D-1}$. Bound the resulting sum by the largest local
coefficient ratio, with a factor $D$ at archimedean places, and sum
using the product formula. The displayed slightly weaker bound suffices.

\subsection{Valuations of a lattice circle}
Assume $P_n\ne\varnothing$. For each split prime $p\mid n$, fix
$p=\pi_p\bar\pi_p$ and put $e_p=v_p(n)$. Unique factorization gives
\begin{equation}\label{eq:gcoord}
 x=\epsilon_x c_n \prod_{\substack{p\mid n\\p\equiv1\bmod4}}
 \pi_p^{a_p(x)}\bar\pi_p^{e_p-a_p(x)},\qquad
 0\le a_p(x)\le e_p,\quad \epsilon_x\in\{1,-1,i,-i\}.
\end{equation}
The prime above $2$ and the inert primes have fixed exponents and are
absorbed in $c_n$. The two complex embeddings of $\K$ define a single
archimedean place. At this place $|x/y|=1$ since $|x|^2=|y|^2=n$.
At each split prime the valuations of the ratio are opposite integers.
Consequently
\begin{equation}\label{eq:distance}
 d(x,y)=\frac12\sum_p |a_p(x)-a_p(y)|\log p .
\end{equation}
This is a pseudometric, with zero distance precisely for unit multiples.

\begin{lemma}\label{lem:circle}
In a zero-sum tuple on $P_n$, the minimum and maximum of
$(a_p(x_i))_{i=1}^m$ each occur at least twice. For a nondegenerate tuple
of length $m\ge4$, with $z_j=x_j/x_3$ for $3\le j\le m$ and $r=x_1/x_2$,
one has
\begin{align}
 \Supp(r)&\subseteq\bigcup_{j=3}^m\Supp(z_j),\label{eq:supp}\\
 UU'&=2+r+r^{-1},\qquad
 U=\sum_{j=3}^m z_j,\qquad U'=\sum_{j=3}^m z_j^{-1},\label{eq:circle}\\
 x_2/x_3&=-U/(1+r),\qquad x_1/x_3=-rU/(1+r).\label{eq:reconstruct}
\end{align}
\end{lemma}
\begin{proof}
If the smallest valuation at $\pi_p$ occurred once, division by that
power and reduction modulo $\pi_p$ would leave exactly one nonzero
term. Apply this also at $\bar\pi_p$ to obtain the maximum assertion.
If all entries from the third onward have the same valuation, the
first two must have equal valuations, proving \eqref{eq:supp}.
Nondegeneracy gives $x_1+x_2\ne0$. Since every $z_j$ and each
$x_i/x_3$ has conjugate equal to its inverse, multiplying
$U=-(x_1+x_2)/x_3$ by its conjugate proves \eqref{eq:circle}.
Solving the sum for $x_2/x_3$ proves \eqref{eq:reconstruct}.
\end{proof}

\section{Extremizers and localization in height}\label{sec:local}

\subsection{Moment induction}
For $m=2k$, orthogonality expresses $\norm{F_a}_m^m$ as a sum over
$x_1+\cdots+x_k=x_{k+1}+\cdots+x_m$ with conjugates on the last $k$
coefficients. Replacing each coefficient by its modulus majorizes
this sum. Majorizing once more by
$b_x=\max(|a_x|,|a_{-x}|)$ costs at most a factor $\sqrt2$ in the
coefficient norm. It suffices to bound
\[
 B_m(n)=\max\{\norm{F_a}_m:a_x=a_{-x}\ge0,\ \norm a_2=1\}
\]
on nonempty circles. For these coefficients $F_a$ is real and the
moment equals the sum of $\prod_i a_{x_i}$ over zero-sum tuples.

For a nonzero $s\in\Z^2$, the equations $x+y=s$ and $x,y\in P_n$
have at most two ordered solutions. Indeed $2x\cdot s=|s|^2$ cuts out a
line on the circle. For $m=4$, orthogonality and Cauchy--Schwarz give
\[
 \norm{F_a}_4^4=\sum_s\left|\sum_{x+y=s}a_xa_y\right|^2
 \le\norm a_2^4+2\sum_{x,y}|a_xa_y|^2\le3\norm a_2^4.
\]
The first term bounds the contribution of $s=0$ by Cauchy--Schwarz.

Fix an even $m\ge6$. Assume the uniform bound through $m-2$ and
suppose there is a sequence with $B=B_m(n)\to\infty$. For each circle
choose a maximizer $a$, which exists by compactness. Write $\mu(x)=a_x^2$.
Define an exchangeable probability law on zero-sum tuples by
\begin{equation}\label{eq:law}
 \Prb(X_1=x_1,\ldots,X_m=x_m)=B^{-m}\prod_{i=1}^m a_{x_i}
 \quad\text{if }\ \sum_i x_i=0.
\end{equation}
For each proper zero subsum of size $j$, necessarily $2\le j\le m-2$,
the total weight of tuples with this subsum is
$(\int F_a^j)(\int F_a^{m-j})$. It is $O_m(1)$ by the induction
hypothesis and monotonicity of norms, including for odd $j$.
The union bound gives
\begin{equation}\label{eq:deg}
 \Prb(\mathbf X\ \text{degenerate})=O_m(B^{-m}).
\end{equation}

\begin{lemma}[Variation at the maximum]\label{lem:variation}
Each $X_i$ has law $\mu$. For any real even function $f$ on $P_n$,
\begin{equation}\label{eq:variation}
 \E f(X_1)f(X_2)\le
 \frac{\E_\mu f^2+(m-2)(\E_\mu f)^2}{m-1}.
\end{equation}
\end{lemma}
\begin{proof}
For small real $t$ of either sign, $a_x(1+tf(x))$ is admissible
after normalization, including at zero coefficients. Maximality gives
\[
 \E\prod_{i=1}^m(1+tf(X_i))
 \le (1+2t\E_\mu f+t^2\E_\mu f^2)^{m/2}.
\]
There is equality at $t=0$. The linear terms agree. Both marginal
laws are even by simultaneous negation, so agreement on even functions
gives equality of the laws. Comparing the quadratic coefficients gives
$\binom m2\E f(X_1)f(X_2)\le
(m/2)\E_\mu f^2+(m(m-2)/2)(\E_\mu f)^2$.
\end{proof}

\subsection{Selecting one height scale}
\begin{lemma}\label{lem:localized}
Along the contradiction sequence there exist centers $x_0\in P_n$,
radii $H\to\infty$ and constants $c_0,C_0,\delta_0>0$ depending only on
$m$ such that the event
\begin{equation}\label{eq:omega}
 \Omega=\{\mathbf X\ \text{nondegenerate},\
       \max_i d(X_i,x_0)\le C_0H,\ \Ht(\mathbf X)\ge c_0H\}
\end{equation}
has probability at least $\delta_0$ for all sufficiently large indices.
\end{lemma}
\begin{proof}
Fix $0<\alpha<1/(4(m-2))$ and let $H$ be the smallest radius of a
closed ball with center in $P_n$ and $\mu$-mass at least $1-\alpha$.
Let $A$ be such a ball, with center $x_0$. It is even. By the marginal
identity and H\"older's inequality,
\[
 (1-\alpha)B\le\mu(A)B
 =B^{1-m}\int_{\T^2} F_{a\one_A}F_a^{m-1}
 \le\norm{F_{a\one_A}}_m\le\sqrt{|A|}.
\]
For bounded $H$, the ratios $x/x_0$ for $x\in A$ range over a fixed
finite set. This follows either from Northcott's theorem or directly
from \eqref{eq:distance}, which bounds the primes and exponents in
the ratio. Thus $H\to\infty$.

For each split $p$ and $1\le t\le e_p$ retain the test
$\one_{\{a_p\ge t\}}$ independently with probability
$1-\exp(-\log p/(2H))$. The probability that $x,y$ have identical
retained values is $\exp(-d(x,y)/H)$. Apply \eqref{eq:variation} to
each cell indicator of a fixed test partition, sum over cells, subtract
from one and average over the tests. This yields
\begin{equation}\label{eq:spread}
 \E[1-e^{-d(X_1,X_2)/H}]
 \ge\frac{m-2}{m-1}\E_{\mu\otimes\mu}[1-e^{-d(x,y)/H}].
\end{equation}
Every ball of radius $H/2$ has mass below $1-\alpha$. The right
side is therefore at least
$b=\alpha(1-e^{-1/2})(m-2)/(m-1)>0$.
Choose $c_0>0$ with $1-e^{-c_0}<b/2$. Then
$\Prb(d(X_1,X_2)\ge c_0H)\ge b/2$.

We next control the upper tail. There is a fixed $D_m>1$ such that
if all but two entries of a nondegenerate tuple lie within $R\ge1$
of $x_0$, then all lie within $D_mR$. Relabel the two entries as
$1,2$. Each $h(z_j)\le2R$. By \eqref{eq:circle} both $U,U'$ have
height $O_m(R)$ and $r$ solves $r^2+(2-UU')r+1=0$.
Equations \eqref{eq:root} and \eqref{eq:reconstruct} give the same bound for
$h(r)$ and $h(x_i/x_3)$ for $i=1,2$. The triangle inequality finishes
the claim.

Put $\beta(R)=\mu\{x:d(x,x_0)>R\}$ and let $K_R$ count entries
outside that ball. On nondegenerate tuples $K_{D_mR}>0$ implies
$K_R\ge3$, hence $K_{D_mR}\le K_R(K_R-1)/2$ there. By
\eqref{eq:deg}, \eqref{eq:variation} and exchangeability,
\[
 \beta(D_mR)\le\frac12\beta(R)+\frac{m-2}{2}\beta(R)^2
                      +O_m(B^{-m}).
\]
For $\beta(R)\le\alpha$ the quadratic expression is at most
$5\beta(R)/8$. Starting at $R=H$, a fixed number of iterations
gives a $C_0$ such that $m\beta(C_0H)<b/4$ for large indices.
Subtracting this probability and \eqref{eq:deg} from the lower
bound $b/2$ proves the assertion, for instance with $\delta_0=b/8$.
\end{proof}

\section{Selecting valuation tests by entropy}\label{sec:entropy}

Let $P=\Prb(\,\cdot\,\mid\Omega)$. We restrict $\Omega$ to the
support of $P$, namely the tuples with $\prod_i a_{x_i}>0$.
This leaves all probabilities and weighted sums unchanged.
For a finite random variable $Y$ let
$\HH(Y)=-\sum_y p_y\log p_y$ with $0\log0=0$.
Conditional entropy is the average over the conditioning variable,
and $\II(Y;Z\mid U)=\HH(Y\mid U)-\HH(Y\mid Z,U)$.
The chain rule follows by factoring a joint probability into conditional
probabilities. Conditioning decreases entropy by concavity of
$-t\log t$. We will use these facts also for vector-valued variables.

\subsection{Tests and their incidence sets}
For each split $p$ use the following tests, keeping only nonempty
ranges of the positive integer $t$,
\[
 \begin{array}{ll}
 b(x)=\one_{\{a_p(x)\ge a_p(x_0)+t\}}, &1\le t\le e_p-a_p(x_0),\\
 b(x)=\one_{\{a_p(x)\le a_p(x_0)-t\}}, &1\le t\le a_p(x_0).
 \end{array}
\]
Write $\mathcal D$ for their finite set and $p_b=p$, $w_b=\log p_b$.
For each entry of a tuple in $\Omega$,
\begin{equation}\label{eq:tests}
 \sum_{b\in\mathcal D}w_b b(x)=2d(x,x_0)\le2C_0H.
\end{equation}
By Lemma~\ref{lem:circle} the set $I_b=\{i:b(X_i)=1\}$ never has size one.

Take $R\subseteq\mathcal D$. Define
\[
 T_i=\{b\in R:b(X_i)=1\},\qquad
 Y_A=\{b\in R:I_b=A\}\quad (A\subseteq [m],\ |A|\ge2).
\]
Here $[m]=\{1,\ldots,m\}$. The vector $Y=(Y_A)_A$ and the vector of
all $T_i$ determine each other, since unlisted tests of $R$ are
inactive. Put $Y_i^*=(Y_A:i\in A)$ and
\begin{equation}\label{eq:SDG}
 S=\sum_i\HH(T_i),\qquad D=\sum_i\E|T_i|,\qquad
 G=\sum_i\HH(Y_i^*)-2\HH(Y).
\end{equation}
Given $T_i$, each member has at most $2^{m-1}$ possible incidence
sets. Also $Y_i^*$ determines $T_i$. Consequently
\begin{equation}\label{eq:row}
 S\le2\HH(Y)+G\le S+(m-1)(\log2)D.
\end{equation}

\begin{lemma}[Entropy of labels shared by two positions]\label{lem:entropy}
Let $\mathcal E$ be the set of unordered pairs in $[m]$,
$M=\binom m2$, and $Y_{-e}=(Y_A:A\ne e)$. For every law on $\Omega$,
\begin{equation}\label{eq:decomp}
 G\ge0,\qquad
 \HH(Y)\le (1+2M)G+\sum_{e\in\mathcal E}\HH(Y_e\mid Y_{-e}).
\end{equation}
\end{lemma}
\begin{proof}
Let $U=(Y_A:|A|\ge3)$ and $V=(Y_e:e\in\mathcal E)$.
Write $U_i,V_i$ for the corresponding lists at position $i$.
In a common order of the components of $U$, the chain rule in each
row conditions on a subset of the preceding components. Each component
appears in at least three rows. Thus
$\sum_i\HH(U_i)\ge3\HH(U)$.
Also $\HH(V_i\mid U_i)\ge\HH(V_i\mid U)$. Hence
\[
 G\ge\HH(U)+G_2,\qquad
 G_2=\sum_i\HH(V_i\mid U)-2\HH(V\mid U).
\]
For any edge order, $G_2$ is a sum of nonnegative differences
\[
 \HH(Y_e\mid U,V_{i,<e})-\HH(Y_e\mid U,V_{<e}),
 \qquad e\in\mathcal E,\ i\in e,
\]
where $<e$ denotes earlier edges. This uses the fact that each
edge occurs exactly twice.

Fix $e=\{i,j\}$ and put $A_i=(Y_f:f\ni i,\,f\ne e)$.
Order first the edges of $A_i$, then $e$. No edge of $A_i$ meets
$j$, so the difference in row $j$ at $e$ is
$\II(Y_e;A_i\mid U)\le G_2$.
With $e$ last, the difference in row $i$ gives
$\HH(Y_e\mid U,A_i)-\HH(Y_e\mid Y_{-e})\le G_2$.
Adding yields $\HH(Y_e\mid U)\le\HH(Y_e\mid Y_{-e})+2G_2$.
Now use $\HH(Y)\le\HH(U)+\sum_e\HH(Y_e\mid U)$.
\end{proof}

\subsection{Selection of the thresholds}
For $P(E)>0$ use the subscript $E$ for the law $P(\cdot\mid E)$.
Fix $\lambda,L>0$ depending only on $m$ to be specified in
Section~\ref{sec:close}. Maximize over events $E\subseteq\Omega$ of positive
$P$-probability and over all $R\subseteq\mathcal D$ the quantity
\begin{equation}\label{eq:objective}
 \Phi(E,R)=S_E-\lambda D_E-L\log(1/P(E)).
\end{equation}
There are finitely many choices. Fix a maximizer and set
$\ell=\log(1/P(E))$. Comparing with $(\Omega,\varnothing)$ gives
$S_E-\lambda D_E\ge L\ell$.

\begin{lemma}[Common sets of primes after conditioning]\label{lem:selection}
Discard all tuples of $P$-probability zero before maximizing \eqref{eq:objective}.
For the maximizing $E,R$ there exist $E'\subseteq E$ with
$P(E'\mid E)\ge 19/20$, fixed sequences $A_s>0$, $\eta_s\to0$
depending only on $m,\lambda$, and prime sets $S_i(t,s)$ depending
on the row $i$ and its label $t$, with the following properties.
For each $\mathbf x\in E'$ and every $s\ge1$,
\begin{align}
 \sum_{i=1}^m w(S_i(T_i,s))&\le A_s H,\label{eq:poolcost}\\
 \sum_{i=1}^m w\big(\Supp(x_i/x_0)\setminus S_i(T_i,s)\big)
   &\le\eta_s H.\label{eq:pooltail}
\end{align}
Moreover,
\begin{equation}\label{eq:lowerentropy}
 S_{E'}-\lambda D_{E'}\ge L\ell-O_{m,L}(1).
\end{equation}
\end{lemma}
\begin{proof}
Every label $t$ attained by $T_i$ on $E$ satisfies $P(E\cap\{T_i=t\})>0$.
For each such $t$ and $b\notin R$ put $q_{ib}(t)=P(b(X_i)=1\mid E,T_i=t)$.
Adding $b$ to $R$ cannot increase \eqref{eq:objective}.
The new label is equivalent to the old label paired with this bit, so
\begin{equation}\label{eq:greedy}
 \sum_i \E_E h_2(q_{ib}(T_i))\le
 \lambda\sum_i\E_E b(X_i),\qquad
 h_2(q)=-q\log q-(1-q)\log(1-q).
\end{equation}
For $u>0$ let $S_i(t;u)$ consist of the primes of tests in $t$ and of
tests $b\notin R$ with $q_{ib}(t)\ge e^{-u}$. Taking the conditional
expectation of \eqref{eq:tests} at $T_i=t$ gives
$w(S_i(t;u))\le2C_0e^uH$. Multiple tests at the same prime only
enlarge this upper bound.

Let $R_u$ be the sum, over all rows, of $w_b b(X_i)$ for
$b\notin R$ with $q_{ib}(T_i)<e^{-u}$. Since $h_2(q)\ge q\log(1/q)$,
multiplying \eqref{eq:greedy} by $w_b$ and summing gives
$\E_E R_u\le 2m C_0\lambda H/u$. If a prime of $x_i/x_0$ is absent
from $S_i(T_i;u)$, at least one active threshold at that prime is
counted by $R_u$. Choose
\[
 \eta_s=2^{-s},\qquad u_s=40m C_0\lambda\,4^s,\qquad
 A_s=2m C_0e^{u_s},\qquad S_i(t,s)=S_i(t;u_s).
\]
Markov's inequality gives $P(R_{u_s}>\eta_sH\mid E)\le2^{-s}/20$.
Their union has probability at most $1/20$. Take its complement in
$E$ for $E'$. This proves both prime bounds simultaneously for all $s$.

To check the entropy cost, set $q=P(E'\mid E)$ and
$J_F=S_F-\lambda D_F$ for the fixed tests. If $q=1$ the conclusion is
immediate. Otherwise set $E''=E\setminus E'$. Revealing the event
indicator in each row costs at most $\log2$, whence
\[
 J_E\le m\log2+qJ_{E'}+(1-q)J_{E''}.
\]
Maximality gives $J_{E''}\le J_E+L\log(1/(1-q))$. Therefore
\[
 J_{E'}\ge J_E-
 \frac{m\log2+L(1-q)\log(1/(1-q))}{q}\ge L\ell-O_{m,L}(1).
\]
The penalty in \eqref{eq:objective} prevents a small discarded event
from carrying an uncontrolled share of the objective.
\end{proof}

\section{From a finite cover to the moment bound}\label{sec:analytic}

Until the end of this section assume Theorem~\ref{thm:cover}. Use the
law $P(\cdot\mid E')$ for all entropies and probabilities of labels.
The sets $S_i(t,s)$ remain those selected using $P(\cdot\mid E)$.
Write $Z$ for the unnormalized weight of $E'$. By
Lemmas~\ref{lem:localized} and~\ref{lem:selection},
\begin{equation}\label{eq:masslower}
 Z=B^m\Prb(\Omega)P(E)P(E'\mid E)\ge (19/20)\delta_0 B^m e^{-\ell}.
\end{equation}
Fix $e\in\mathcal E$, relabeling it as $\{1,2\}$. Put
$W=Y_{-e}$ and $J=Y_e$. For $W=w$, the row labels $T_i$ for $i\ge3$
are fixed. For $i=1,2$ they are the disjoint unions of a fixed set
with $J$. Thus distinct values of $J$ give disjoint cells in each
of the first two rows.

For $W=w$ let $S_s$ be the union of $S_i(T_i,s)$ for $i=3,\ldots,m$.
A prime outside $S_s$ appearing in a ratio $x_i/x_3$ must occur in
$x_i/x_0$ or $x_3/x_0$. Taking unions before summing over primes,
\eqref{eq:poolcost} and \eqref{eq:pooltail} give \eqref{eq:pool} with
$c=c_0$, $C=2C_0$ and the sequences just chosen. Consequently the
same list of at most $K_*$ covering conditions works for \emph{every}
value of $J$ at this fixed $w$. The value of $K_*$ is uniform in
$w$, $n$ and the weights.

\subsection{Normalization and interpolation}
For a label $t$ of positive mass put
\[
 \nu_i(t)=\sum_{x\in P_n:T_i(x)=t}a_x^2,\qquad
 f_{i,t}(x)=\frac{a_x\one_{\{T_i(x)=t\}}}{\sqrt{\nu_i(t)}} .
\]
Here $T_i(x)=\{b\in R:b(x)=1\}$ is defined on the full circle.
Each $\nu_i$ is a probability distribution on all row labels.
Each $f_{i,t}$ has $\ell^2$ norm one. Neither quantity is computed
by restricting the original coefficient vector to the good event.
For $(W,J)=(w,j)$ let $t_i(w,j)$ be its row labels and define
\begin{align}
 Z_{w,j}&=\sum_{\mathbf x\in E':(W,J)=(w,j)}\prod_i a_{x_i},\nonumber\\
 A_{w,j}&=\frac{Z_{w,j}}{\prod_i\sqrt{\nu_i(t_i(w,j))}}
 =\sum_{\mathbf x\in E':(W,J)=(w,j)}
                       \prod_i f_{i,t_i(w,j)}(x_i).
 \label{eq:normalized}
\end{align}
Only positive-weight cells are used in these formulas.

For $m\ge8$ put $q=2\lfloor m/4\rfloor$. Then $m/3<q\le m/2$.
Choose $\theta$ and $s$ by
\begin{equation}\label{eq:theta}
 \frac3m=\frac{\theta}{2}+\frac{1-\theta}{q},\qquad
 \frac1s=1-\frac{\theta}{2}.
\end{equation}
For $m=6$ use $\theta=1$, $s=2$. In both cases $0<\theta\le1$.

\begin{lemma}[Interpolation with two free summands]\label{lem:gain}
For every finite vector $\gamma=(\gamma_j)_j$ of nonnegative numbers,
\begin{equation}\label{eq:interp}
 \sum_j\gamma_j A_{w,j}\le
 C_{m,K_*} B^{m-2\theta}\norm{\gamma}_{\ell^s}.
\end{equation}
\end{lemma}
\begin{proof}
Treat one condition \eqref{eq:cover} and sum the resulting upper bounds.
All weights are nonnegative, so overlaps cause no difficulty. Write
$f_{i,j}=f_{i,t_i(w,j)}$ for $i=1,2$ and $f_i=f_{i,t_i(w,j)}$
for $i\ge3$.

Let $\Lambda\subseteq\qa^2$ be the additive group generated by the
frequencies below. Give $\Lambda$ the discrete topology. It is finitely
generated and torsion free, hence free abelian. On its compact dual
$\widehat\Lambda$ use Haar probability measure and write
$\chi_\xi(\omega)=\omega(\xi)$ for $\xi\in\Lambda$.
The integral of a product of characters is one if its
frequencies sum to zero, and zero otherwise. Thus computations of even
moments depend only on additive relations among their frequencies.

For the first pair set
\[
 G_j=\sum_{\substack{x,y\in P_n\\ x+y\ne0}}
 f_{1,j}(x)f_{2,j}(y)
 \sum_{v\in\mathcal V(x,y)}\chi_{(x+y,-v)} .
\]
For $i\ge3$ put $L_i=\sum_{x\in P_n}f_i(x)\chi_{(x,c_i x)}$.
The integral of $(\sum_j\gamma_jG_j)\prod_{i=3}^m L_i$ counts,
with their weights, all tuples satisfying the prescribed row cells,
the zero-sum identity and the chosen condition. Dropping any other
restrictions only increases this count. The exclusion $x+y=0$ is
legitimate by nondegeneracy.

For any fixed output frequency of the first pair, its nonzero first
component determines at most two ordered pairs $(x,y)$ on the circle.
Each such pair belongs to at most one $j$ by disjointness in the first
row. By \eqref{eq:fibercap} each pair gives at most $\Delta_m$ second
components.
Cauchy--Schwarz at each output frequency and Parseval now give, even
for complex $\gamma$,
\begin{equation}\label{eq:L2pair}
 \left\|\sum_j\gamma_jG_j\right\|_2^2
 \le 2\Delta_m\sum_j|\gamma_j|^2
       \sum_{x,y}f_{1,j}(x)^2 f_{2,j}(y)^2
 =2\Delta_m\norm\gamma_2^2.
\end{equation}
When $m\ge8$, expand the even moment $\norm{G_j}_q^q$ and discard the
equation in the second frequency. Each of the $q$ pair occurrences has
at most $\Delta_m$ choices of $v$. Restoring also the pairs of sum zero,
positivity gives
\[
 \norm{G_j}_q\le \Delta_m\norm{F_{f_{1,j}}F_{f_{2,j}}}_{L^q(\T^2)}
 \le \Delta_m\norm{F_{f_{1,j}}}_{2q}\norm{F_{f_{2,j}}}_{2q}
 \le 2\Delta_m B^2 .
\]
The last inequality uses $2q\le m$ and the even majorant at the start of
Section~\ref{sec:local}. The triangle inequality gives the $\ell^1\to L^q$
bound with this norm. Riesz--Thorin interpolation with
\eqref{eq:L2pair} at \eqref{eq:theta} yields
\begin{equation}\label{eq:Ginterp}
 \left\|\sum_j\gamma_jG_j\right\|_{m/3}
 \le (2\Delta_m)^{1-\theta/2}B^{2-2\theta}\norm\gamma_s .
\end{equation}
For $m=6$ this follows directly from \eqref{eq:L2pair}.

Choose indices $a,b\ge3$ with $c_a\ne c_b$.
If $u+v=c_a u+c_b v=0$ then $u=v=0$. Taking $u$ and $v$ to
be the two signed sums of frequencies in the moment expansion gives
\[
 \norm{L_a L_b}_m^m
   =\norm{F_{f_a}}_m^m\norm{F_{f_b}}_m^m .
\]
This proves the needed factorization also for coefficients outside
$\K$. Each remaining $\norm{L_i}_m$ equals $\norm{F_{f_i}}_m$.
Apply H\"older with exponent $m/3$ for \eqref{eq:Ginterp} and exponent
$m$ for the product $L_aL_b$ and the $m-4$ individual factors.
Since $3/m+(m-3)/m=1$, the power of $B$ is
$2-2\theta+2+(m-4)=m-2\theta$. Summing over the cover proves
\eqref{eq:interp}.
\end{proof}

\subsection{Restoring arbitrary weights}
Let $p_{w,j}=Z_{w,j}/Z$ and let $p(j\mid w)$ be its conditional masses.
These are the probabilities of the labels under $P(\cdot\mid E')$.
By $\ell^s$ duality in Lemma~\ref{lem:gain} and $s'=2/\theta$,
\begin{equation}\label{eq:dual}
 \bigg(\sum_j A_{w,j}^{s'}\bigg)^{1/s'}\le C_{m,K_*}B^{m-2\theta}.
\end{equation}
Since the vector $A_{w,\cdot}$ is nonnegative, the restriction on
$\gamma$ in \eqref{eq:interp} does not affect duality.
Abbreviate $p_j=p(j\mid w)$. Jensen's inequality gives
\begin{align*}
 \sum_j p_j\log A_{w,j}
 &=\frac1{s'}\sum_j p_j\log\frac{A_{w,j}^{s'}}{p_j}
           +\frac1{s'}\sum_j p_j\log p_j\\
 &\le(m-2\theta)\log B+\log C_{m,K_*}
                  -\frac{\theta}{2}\HH(J\mid W=w).
\end{align*}
On the other hand \eqref{eq:normalized} gives the exact identity
\begin{equation}\label{eq:gibbs}
 \log Z=\HH(W,J)+\E\log A_{W,J}
                  +\frac12\sum_i\E\log\nu_i(T_i).
\end{equation}
If $p_i$ denotes the current law of $T_i$, Jensen's inequality applied
to $\nu_i(t)/p_i(t)$ on its support gives
$\E\log\nu_i(T_i)\le-\HH(T_i)$. Averaging the preceding estimate
over $w$ and inserting it into \eqref{eq:gibbs} gives
\[
 \log Z\le (m-2\theta)\log B+\log C_{m,K_*}
           +\HH(Y)-\frac{\theta}{2}\HH(Y_e\mid Y_{-e})-\frac S2 .
\]
This calculation requires no independence of the labels. Combining
\eqref{eq:masslower} and \eqref{eq:row} yields, simultaneously for all
$e\in\mathcal E$,
\begin{equation}\label{eq:penultimate}
 2\theta\log B+\frac G2+\frac{\theta}{2}\HH(Y_e\mid Y_{-e})
 \le c_mD+\ell+O_{m,K_*}(1),\qquad c_m=\frac{m-1}{2}\log2 .
\end{equation}

\subsection{Closing the induction}\label{sec:close}
By \eqref{eq:row} and Lemma~\ref{lem:entropy},
\[
 S\le(3+4M)G+2\sum_{e\in\mathcal E}\HH(Y_e\mid Y_{-e}).
\]
Average \eqref{eq:penultimate} over the $M$ pairs. With
\[
 \sigma_m=\min\left\{\frac{1}{2(3+4M)},\,\frac{\theta}{4M}\right\}
\]
one obtains
\begin{equation}\label{eq:whole}
 2\theta\log B+\sigma_m S\le c_mD+\ell+O_{m,K_*}(1).
\end{equation}
The coefficients $\theta,\sigma_m,c_m$ depend only on $m$. Thus at
the outset of \eqref{eq:objective} we may and do choose
\[
 \lambda=(c_m+1)/\sigma_m,\qquad L=2/\sigma_m.
\]
These choices fix the sequences in Lemma~\ref{lem:selection} before
any covering constant is invoked. Only the additive constant in
\eqref{eq:whole} depends on the size of the cover.
Using \eqref{eq:lowerentropy} gives
\begin{equation}\label{eq:end}
 2\theta\log B+D+\ell\le O_m(1).
\end{equation}
As $D,\ell\ge0$, this contradicts $B\to\infty$.
This proves the induction step subject to Theorem~\ref{thm:cover}.

\begin{remark}[The first exponents]
For $m=6$ the pair estimate uses only orthogonality, and the exponent
of $B$ in \eqref{eq:interp} is $4$. For $m=8$ and $m=10$ one has
$q=4$ in both cases. The values of $\theta$ are $1/2$ and $1/5$,
respectively. In particular the tenth moment uses
$\ell^{10/9}\to L^{10/3}$ for the pair operator, gives $B^{48/5}$
in \eqref{eq:interp}, and gains $\HH(Y_e\mid Y_{-e})/10$ in
\eqref{eq:penultimate}. Only strict positivity of the gain is
needed for each fixed $m$.
\end{remark}

\section{Generic tuples on a fiber power}\label{sec:fields}

To prove Theorem~\ref{thm:cover} we argue by contradiction. We choose a
tuple avoiding every cover of bounded complexity. We then need $N$
copies which are generic over the same parameters. The point of
Lemma~\ref{lem:copies} is that every estimate on the original tuple
survives on each copy, including lower bounds on heights.

\subsection{Families of unbounded covering number}\label{sec:contrafamily}
Fix the parameters $m,c,C,(A_s),(\eta_s)$ in Theorem~\ref{thm:cover}.
We allow only conditions of the form \eqref{eq:cover} with the
polynomial description \eqref{eq:polyfiber}, including its degree
bound and its convention for empty fibers. The complexity of a cover
is its number of conditions. A collection of bounded height diameter
has a bound on this complexity
depending only on the diameter and $m$. Indeed the ratios
$x_j/x_3$ range over a finite set in $\K$ by \eqref{eq:distance}.
For each possible list of ratios at $3,\ldots,m$ choose
$c_3=1$, $c_4=\cdots=c_m=0$ and take
$Q(T,Y)=(\sum_{j=3}^m z_j)Y-1$. Its leading coefficient cannot
vanish on a nondegenerate tuple.

If the theorem fails, we can therefore take data indexed by
$k\ge1$, with heights $H_k\to\infty$ and finite nonempty collections
$\mathcal X_k$ satisfying \eqref{eq:pool}, whose minimal complexities
tend to infinity. Choose a nonprincipal ultrafilter $\mathcal U_0$
on the positive integers. A subset $A$ of
$\mathcal I=\{(k,\mathbf x):\mathbf x\in\mathcal X_k\}$ is called
small here if, for some fixed $K$, its sections $A_k$ admit covers
of complexity at most $K$ for $\mathcal U_0$-almost every $k$.
The conditions may vary with $k$. Small sets form a proper ideal,
since complexities are subadditive under finite unions. The complements
extend to an ultrafilter $\mathcal U$ on $\mathcal I$. It projects to
$\mathcal U_0$ because the preimage of every $\mathcal U_0$-null set
is small. In particular, no member of $\mathcal U$ is small.

We recall the sequence convention to make the quantifiers explicit.
Two sequences indexed by $\mathcal I$ agree in the ultraproduct if
their equality set belongs to $\mathcal U$. A property holds almost
everywhere if its truth set belongs to the relevant ultrafilter.
Finite intersections preserve this property. A sequence is $O(H)$
if its absolute value is at most a fixed multiple of $H_k$ almost
everywhere. It is $o(H)$ if this holds for every positive multiple,
with the truth set allowed to depend on the multiple.
The field $\mathcal K=\prod_{\mathcal U}\qa$ is algebraically closed.
Indeed any fixed polynomial of positive degree in this field can be
solved coordinate by coordinate wherever its leading coefficient
is nonzero.

Inside $\mathcal K$ use the following subfields, with degrees taken
over $\Q$:
\begin{align*}
 \Bf&=\{[b_k]: b_k\text{ depends only on }k,\quad
             \deg b_k=O(1),\ h(b_k)=O(H)\},\\
 \Lf&=\{[u_{k,\mathbf x}]:\deg u_{k,\mathbf x}=O(1),\
                                  h(u_{k,\mathbf x})=o(H)\}.
\end{align*}
The degree bound on a compositum is at most the product of the degree
bounds, and the elementary height inequalities give closure under
field operations. Both fields are algebraically closed by
\eqref{eq:root} and the coordinatewise degree bound for roots of
a fixed-degree polynomial. For $\Bf$ choose all the roots as
sequences of the base index alone. The resulting factorization splits
the polynomial in $\Bf$. In particular $\Cf=\Bf\cap\Lf$ is also
algebraically closed. All three fields contain the diagonal $\qa$.

Let $z_3=1,z_4,\ldots,z_m,r$ now denote the classes of the ratios in
Lemma~\ref{lem:circle} for the variable tuple. Call this finite list
$\mathcal Z$. Every entry has degree at most two and height $O(H)$.
For each $s$, its joint support off the fixed $S_{k,s}$ has weight
at most $\eta_s H_k$, by \eqref{eq:supp} and \eqref{eq:pool}.
Write
\[
 \Ff=\acl_{\mathcal K}\big(\Bf(\Lf,\mathcal Z)\big).
\]
Here $\acl$ denotes all elements algebraic over the indicated field
in $\mathcal K$. The fields are stable under coordinatewise complex
conjugation. In particular $\bar z_j=z_j^{-1}$ and $\bar r=r^{-1}$.

\subsection{Independent copies over the same data}
The next lemma supplies the required independence over the moving
field $\Bf$. Choosing tuples independently from an arbitrary measure
would give no such guarantee.

\begin{lemma}[Evaluation on a fiber power]\label{lem:copies}
Let $v$ be a finite tuple of elements of $\mathcal K$ of bounded degree
and height $O(H)$, and let $Y$ be its affine locus over $\Bf$, defined
by all polynomial relations over $\Bf$. Fix an integer $N\ge1$.
There exists an ultrafilter $\mathcal U_N$ on the set of
$(k,\mathbf x^{(1)},\ldots,\mathbf x^{(N)})$, with all
$\mathbf x^{(\nu)}\in\mathcal X_k$, such that
\begin{enumerate}[label=\textup{(\roman*)}]
 \item each projection to $(k,\mathbf x^{(\nu)})$ has ultrafilter
 $\mathcal U$,
 \item the tuple $(v^{(1)},\ldots,v^{(N)})$ is generic on $Y^N$
 over $\Bf$ in $\prod_{\mathcal U_N}\qa$.
\end{enumerate}
Generic means that every polynomial over $\Bf$ nonzero on $Y^N$
has nonzero value. The embeddings of $\Bf$ through the different
projections agree.
\end{lemma}
\begin{proof}
Fix a set $D\in\mathcal U$. Shrink it so that degree and height bounds
on the representatives of $v$ hold pointwise. For each integer $d$
choose monomials $M_1,\ldots,M_s$ forming a $\Bf$-basis of the
restrictions to $Y$ of polynomials of degree at most $d$.
For $\mathcal U_0$-almost all $k$ the vectors
\[
 (M_1(v_{k,\mathbf x}),\ldots,M_s(v_{k,\mathbf x})),
 \qquad \mathbf x\in D_k,
\]
span $\qa^s$. Otherwise choose, on a base set of full ultrafilter
measure, a maximal independent family of rank $t<s$. We can fix $t$
and a nonzero pivot minor on a set of full measure, since there are
finitely many choices of ranks and column sets. With one extra column,
the signed maximal minors give a nonzero annihilating vector, supported
on these $t+1$ columns. If $t=0$ take a coordinate vector. All entries
are polynomials of fixed degree in a bounded number of evaluations,
so their degrees are bounded and their heights are $O(H_k)$.
The vectors chosen this way depend on $k$ alone. They give a nonzero
vector over $\Bf$ annihilating $(M_i(v))_i$ on $D$, contrary to the
definition of the locus.

The locus is integral and geometrically integral because $\Bf$ is
algebraically closed. The coordinate ring of $Y^N$ is the tensor
product of its coordinate rings. Any nonzero polynomial function on
$Y^N$ of degree at most $d$ in each block has a nonzero expansion in
the products of the $M_i$. The expansion agrees with its given
polynomial representative modulo the ideals of the individual blocks.
Only finitely many identities from these ideals are needed. Shrink
$D$ again so that these identities specialize correctly at each
point of $D_k$ and the base coefficients satisfy the required finite
identities. At least one expansion coefficient is nonzero for
$\mathcal U_0$-almost every $k$. By the spanning assertion the
evaluation tensors on $D_k^N$ span the full tensor space, hence some
tuple in $D_k^N$ has nonzero evaluation.

For finitely many nonzero functions take their product, still nonzero
by integrality. For finitely many membership conditions on individual
copies take the intersection of the corresponding members of
$\mathcal U$ for $D$. The preceding argument proves the finite
intersection property for all projected membership conditions and
all these nonvanishing conditions together. Extend the family to an
ultrafilter. The marginal ultrafilters contain $\mathcal U$, hence
equal it. Polynomial relations on each copy hold by the marginal
property. The remaining nonvanishing conditions give (ii).
\end{proof}

\section{Logarithmic derivatives from the height inequality}\label{sec:height}

Choose a transcendence basis $\mathcal T$ of $\Ff/\Bf$ from the
nonzero elements of $\Lf\cup\mathcal Z$. Such a choice is possible by
maximal algebraic independence. For $t_\alpha\in\mathcal T$, let
$\partial_\alpha$ be the $\Bf$-derivation that takes $t_\alpha$ to
$t_\alpha$ and all other basis elements to zero. It extends uniquely
through the algebraic extension in characteristic zero by differentiating
minimal polynomials. The joint constants of these derivations are
exactly $\Bf$. Indeed, an element uses only finitely many basis
elements. If all derivatives vanish, its differential over $\Bf$
vanishes, since the differentials of the basis form a basis of the
module of differentials after separable algebraic extension.
A transcendental element could itself be extended to a transcendence
basis and would have a nonzero differential. Thus the element is
algebraic over the algebraically closed field $\Bf$.

\begin{proposition}[Relative logarithmic derivatives]\label{prop:derivatives}
For every $\alpha$,
\[
 \partial_\alpha\Lf\subseteq\Lf,\qquad
 \frac{\partial_\alpha z}{z}\in\Lf \quad(z\in\mathcal Z).
\]
\end{proposition}

\subsection{A fixed equation for a derivative}
It suffices to show $A=\partial_\alpha y/y\in\Lf$ for every
$y\in\Lf^\times\cup\mathcal Z$. If $y$ belongs to $\mathcal T$ or
$\Bf^\times$, the assertion is immediate. Otherwise take a finite
sublist $t=(t_1,\ldots,t_q)$ of $\mathcal T$ containing the
differentiated variable, relabeled $t_1$, such that $y$ is algebraic
over $\Bf(t)$. Its primitive irreducible equation, after clearing
denominators and removing content, is
\begin{equation}\label{eq:Aformula}
 P(b;t,y)=0,\qquad
 A=-\frac{t_1 P_{t_1}(b;t,y)}{yP_y(b;t,y)}.
\end{equation}
Here $b$ is the finite tuple of nonzero coefficients and $P$ is
a fixed polynomial expression in those coefficients and the variables.
The denominator is nonzero by separability. The equation generates
the ideal of the locus of $(t,y)$ over $\Bf$ by Gauss's lemma.
In particular this locus is a geometrically integral hypersurface.
The value $A$ has bounded degree and height $O(H)$ by the fixed rational
expression. If $A\notin\Lf$, there is a fixed $\delta>0$ such that
\begin{equation}\label{eq:Alower}
 h(A)\ge\delta H\quad\text{almost everywhere}.
\end{equation}
We show that \eqref{eq:Alower} contradicts Theorem~\ref{thm:v}.

Fix $N$ and apply Lemma~\ref{lem:copies} to $v=(t,y)$. In the resulting
algebraically closed ultraproduct let $K_N^0$ be the field generated
over $\qa$ by $b$ and the $N$ tuples $(t^{(\nu)},y^{(\nu)})$.
Select a transcendence basis $\beta_1,\ldots,\beta_d$ of $\qa(b)/\qa$
from the entries of $b$. Relative genericity implies that all the
$t_a^{(\nu)}$ together are independent over $\Bf$. Hence
\[
 \trdeg_{\qa} K_N^0=d+Nq,
 \qquad (\beta_1,\ldots,\beta_d,(t_a^{(\nu)})_{\nu,a})
 \text{ is a transcendence basis}.
\]
The individual $A_\nu$ obtained from \eqref{eq:Aformula} all satisfy
\eqref{eq:Alower}, since every marginal is $\mathcal U$.
Likewise every copy of an element of $\Lf$ from our finite list
has height $o(H)$. Working in the ultraproduct ensures these statements
hold simultaneously for any fixed finite number of copies.

\subsection{A divisor bound on a root cover}
Let $\mathcal G$ be the finite list consisting of the $\beta_j$ and
all $t_a^{(\nu)},y^{(\nu)}$. For an integer $e\ge1$ adjoin an $e$-th
root of every member of $\mathcal G$ to $K_N^0$ within the same
ultraproduct. Take a smooth projective model $X$ over $\qa$ of the
resulting field, on which all $f\in\mathcal G$ and all $A_\nu$ are
morphisms to $\PP^1$. Such a model is obtained by taking a projective
model, taking the closure of the graph of the listed rational maps
and applying resolution in characteristic zero \cite{Hironaka}.
All these choices use finitely many algebraic constants. By enlarging
a number field $K$ we may define the geometrically integral model,
the functions and a projective embedding over $K$. The model and field
are fixed for this $N,e$.

The chosen inclusion of the function field into the ultraproduct gives
a generic point of $X$ over $\qa$. In an affine chart its projective
coordinates are fixed rational expressions in $b$, the copies and the
adjoined roots, with algebraic coefficients. Evaluating coordinatewise
gives a sequence of algebraic points $P$ of $X$, defined almost
everywhere, avoiding any prescribed proper closed subset over $\qa$
almost everywhere. Indeed each of the finitely many equations of the
chart holds on a member of the ultrafilter, as does the nonvanishing
of a polynomial excluding a given proper closed subset. This applies
also to the exceptional set in \eqref{eq:v}, however it depends on
the fixed model, the degree bound and $\eps$. For the chosen
hyperplane bundle $A_X$,
\begin{equation}\label{eq:ample}
 h_{A_X}(P)=O_{N,e}(H),\qquad [K(P):\Q]=O_{N,e}(1),
\end{equation}
where constants may also depend on the original finite equation.
In fact each coordinate expression uses a fixed number of bounded-degree
elements of height $O(H)$, and $h(f^{1/e})=h(f)/e$.

Put
\[
 \omega=\bigwedge_{\ell=1}^d\dl\beta_\ell
            \wedge\bigwedge_{\nu=1}^N\bigwedge_{a=1}^q\dl t_a^{(\nu)} .
\]
It is a nonzero rational top form, with the empty wedge interpreted
as one. For $J\subseteq[N]$ replace the factor $\dl t_1^{(\nu)}$
by $\dl y^{(\nu)}$ in the copies indexed by $J$. Differentiation
of the defining equation on each copy gives
\begin{equation}\label{eq:wedges}
 \omega_J=\left(\prod_{\nu\in J} A_\nu\right)\omega .
\end{equation}
Indeed terms from differentiating $b$ are linear combinations of the
$\dd\beta_\ell$, and terms from the other $t_a^{(\nu)}$ repeat a
factor. The finite separable root extension preserves these identities.

Let $D_0$ be the reduced union of the zero and pole divisors of the
functions in $\mathcal G$. At the generic point of a prime divisor
write $f=\pi^k u$ with $u$ a unit. In $\dl f=k\dd\pi/\pi+\dl u$
only the first term can have a pole. A wedge with two copies of
$\dd\pi/\pi$ vanishes, so each $\omega_J$ has at most simple poles
on $D_0$ and is regular away from $D_0$. At a given prime divisor
$E$, take $J=\{\nu:\val_E A_\nu<0\}$ in \eqref{eq:wedges}.
The resulting inequality at $E$, for all $E$, proves
\begin{equation}\label{eq:divisor}
 \Div(\omega)+D_0\ \ge\ \sum_{\nu=1}^N A_\nu^*[\infty].
\end{equation}
All valuations of each $f\in\mathcal G$ are divisible by $e$, including
on exceptional divisors, since the root is in the function field of
$X$. Consequently
\[
 eD_0\ \le\ \sum_{f\in\mathcal G} f^*([0]+[\infty]).
\]
Apply functoriality, additivity and the lower bound for heights of
effective divisors off their supports \cite[Theorem 4.8]{Silverman}.
The point just constructed avoids these supports. Since
$\Div(\omega)$ represents $K_X$, we obtain
\begin{equation}\label{eq:canonical}
 \sum_{\nu=1}^N h(A_\nu)\le
 h_{K_X}(P)+\frac{C_N}{e}H+O_{N,e}(1).
\end{equation}
Here $C_N$ bounds $2\sum_{f\in\mathcal G}h(f)/H$ almost everywhere.
It is chosen before $e$, using the original functions on the copies.
Only the bounded errors and the ample height constant in
\eqref{eq:ample} may depend on the root cover.

\subsection{Counting ramification only once}
We give the details because multiplying the cost of the common primes
by $N$ would defeat the argument.

\begin{lemma}\label{lem:ram}
\leavevmode
\begin{enumerate}[label=\textup{(\roman*)}]
\item For a nonzero algebraic number $\xi$ of degree at most $D$,
the rational primes ramified in $\Q(\xi)$ or below a nonzero
valuation of $\xi$ have total weight $O_D(1+h(\xi))$.
\item For a number field $F$ of degree at most $D$ ramified only over
primes in $\mathcal P$, one has $d(F)\le w(\mathcal P)+O_D(1)$.
\end{enumerate}
\end{lemma}
\begin{proof}
For (i), let $f\in\Z[T]$ be the primitive irreducible polynomial.
Its Mahler measure is $\exp((\deg f)h(\xi))$ by the product formula
(or by applying the local Gauss norm to the factorization of $f$).
The elementary symmetric polynomials bound every coefficient by
$2^D$ times this measure. The leading and constant coefficients and
the discriminant are nonzero integers with total logarithmic size
$O_D(1+h(\xi))$, since the discriminant is a fixed polynomial in the
coefficients at each degree. Outside their prime divisors $f$ becomes
monic after division by a unit, has unit constant term and separable
reduction. Its roots are units in unramified extensions by Hensel's
lemma over an unramified splitting field of the reduction.

For (ii), let $L/\Q_p$ have ramification index $a$ and maximal
unramified subextension $L_0$. A uniformizer $\pi$ of $L$ has
Eisenstein polynomial $f$ of degree $a$ over $L_0$ and generates
$\mathcal O_L$ over $\mathcal O_{L_0}$. Thus
$\mathfrak D_{L/\Q_p}=\mathfrak D_{L/L_0}=(f'(\pi))$
by \cite[Ch.~III, \S6, Cor.~2 to Prop.~11, p.~56, and proof of
Prop.~13, p.~58]{Serre}. With $v_L(\pi)=1$, the nonzero terms of
$f'(\pi)$ have distinct valuations modulo $a$. Hence
$v_L(f'(\pi))\le v_L(a\pi^{a-1})=a-1+a v_p(a)$
\cite[Ch.~III, \S6, Remark~1 after Prop.~13, p.~58]{Serre}.
If $p\nmid a$, all lower terms have valuation at least $a$, so the
different exponent is $a-1$.
For $p>D$ all extensions are tame, and the contribution to $d(F)$ is
\[
 \frac{\sum_{\mathfrak p\mid p} f_{\mathfrak p}(a_{\mathfrak p}-1)}
 {[F:\Q]}\log p\le\log p,
\]
where $f_{\mathfrak p}$ is the residue degree.
The upper bound for the different and
$\sum_{\mathfrak p\mid p}a_{\mathfrak p}f_{\mathfrak p}=[F:\Q]$
bound the sum at $p\le D$ by a constant depending only on $D$.
\end{proof}

For each specialized point let $F$ be the field generated by $K$,
$i$, the coordinates $b$, all the copied $t,y$, and the chosen
$e$-th roots. The coordinate expressions for $P$ ensure
$K(P)\subseteq F$, after including any fixed algebraic constants in $K$.
The tower formula for discriminants gives $d(K(P))\le d(F)$.
The degree $[F:\Q]$ is bounded for fixed $N,e$. Outside primes
dividing $e$, adjoining an $e$-th root of a unit over an unramified
local field is unramified, by the same separable reduction argument
used above. Composita of unramified local extensions remain unramified.

The parameters $b$ and their possible zero and pole primes cost at most
$C_bH+O_b(1)$ by Lemma~\ref{lem:ram}\textup{(i)}, with $C_b$ fixed independently
of $s,N,e$. Each copied element belonging to $\Lf$ costs $o(H)$ by
the same lemma, and there are a fixed number for fixed $N$.
The remaining entries belong to $\K$ in every specialization. For
any fixed $s$ their exceptional primes in the $N$ copies together
are contained in the common $S_{k,s}$ and the union of $N$ additional
sets, each of weight at most $\eta_sH$. This uses \eqref{eq:supp},
so no separate support bound is needed for $r$. Primes dividing $e$,
the discriminant of $K$ or $2$ have fixed total weight.
Part (ii) now gives
\begin{equation}\label{eq:ramification}
 d(K(P))\le (C_b+A_s+N\eta_s)H+o_{N,e}(H)+O_{N,e}(1).
\end{equation}
Each prime of $S_{k,s}$ contributes at most once to the weight of the
union, regardless of the number of copies in which it occurs. The
normalization by the full degree in Lemma~\ref{lem:ram}(ii) preserves this bound.

\begin{proof}[Proof of Proposition~\ref{prop:derivatives}]
Apply Theorem~\ref{thm:v}, the empty-boundary case of
\cite[Theorem A]{OpenAI}, on $X$ with the degree bound in \eqref{eq:ample}.
The generic point construction permits the resulting exceptional set
to depend on all the fixed data. Combining
\eqref{eq:Alower}, \eqref{eq:canonical}, \eqref{eq:ramification} and \eqref{eq:ample} and dividing by
$H$ gives, for fixed choices of parameters,
\[
 N\delta\le C_b+A_s+N\eta_s+C_N/e+\eps C_{N,e}+o(1).
\]
Choose $s$ with $\eta_s<\delta/5$, then $N$ with
$(C_b+A_s)/N<\delta/5$. Choose $e$ with $C_N/(Ne)<\delta/5$,
then $\eps>0$ with $\eps C_{N,e}/N<\delta/5$.
The final error divided by $N$ is smaller than $\delta/5$ on a
member of the ultrafilter. This is impossible. Thus $h(A)=o(H)$,
and the degree bound after \eqref{eq:Aformula} gives $A\in\Lf$.
Multiplying by $y$ for $y\in\Lf^\times$ proves preservation of $\Lf$,
with zero immediate. The argument applies separately to every
derivation and every indicated generator.
\end{proof}

\section{From logarithmic derivatives to finite fibers}\label{sec:rigidity}

\subsection{Separation of multiplicative classes}
\begin{lemma}\label{lem:classes}
The fields $\Bf$ and $\Lf$ are linearly disjoint over $\Cf$ in
$\Ff$. In any minimally dependent list over $\Lf$ of Laurent
monomials in $\mathcal Z$, every quotient of two members lies in
$\Bf^\times\Lf^\times$.
\end{lemma}
\begin{proof}
If a $\Cf$-independent list in $\Bf$ is dependent over $\Lf$, take
a minimal dependent sublist and normalize its relation to have first
coefficient one. Differentiating by any $\partial_\alpha$ gives an
$\Lf$-relation without the first term by Proposition~\ref{prop:derivatives}.
Minimality forces all differentiated coefficients to vanish.
All coefficients are then common constants in $\Lf$, hence in
$\Cf$. This contradiction proves linear disjointness.

Now let $\sum_i a_i u_i=0$ be a minimal relation among the monomials,
with $a_i\in\Lf^\times$. For each $\partial=\partial_\alpha$ one has
\[
 \sum_i a_i u_i
       \left(\frac{\partial a_i}{a_i}+\frac{\partial u_i}{u_i}\right)=0 .
\]
The parentheses belong to $\Lf$ by Proposition~\ref{prop:derivatives} and the
product rule. The relation space is one-dimensional, as eliminating
one coefficient from two independent relations would contradict
minimality. The parentheses are therefore equal for all $i$.
Thus every $a_i u_i/(a_j u_j)$ is killed by all the derivations
and belongs to $\Bf^\times$. This proves the second assertion.
\end{proof}

Consider the subgroup $\Gamma$ generated by the classes of the
elements of $\mathcal Z$ in $\Ff^\times/(\Bf^\times\Lf^\times)$.
If $x^d=bu$ with $b\in\Bf^\times$ and $u\in\Lf^\times$, take $d$-th
roots separately in the two algebraically closed fields. Their product
differs from $x$ by a root of unity, which belongs to both fields.
The quotient is torsion free. Thus $\Gamma$ is free abelian of finite
rank $a$.

\begin{lemma}\label{lem:factor}
For the generic tuple all elements of $\mathcal Z$ have zero class
in $\Gamma$.
\end{lemma}
\begin{proof}
Lift a basis of $\Gamma$ to Laurent monomials $\tau_1,\ldots,\tau_a$
in $\mathcal Z$. In particular $\bar\tau_i=\tau_i^{-1}$.
For a Laurent monomial $v$ of class $\nu\in\Z^a$, define the formal lift
\[
 \widehat v=(v/\tau^\nu)T^\nu\in
     \Ff[T_1^{\pm1},\ldots,T_a^{\pm1}].
\]
This lift is multiplicative. It respects the involution $*$ which
conjugates coefficients and sends $T_i$ to $T_i^{-1}$.
We justify lifting an additive identity here. Every $\Lf$-linear
relation among the monomials splits into relations in the individual
classes. Indeed its support contains a minimally dependent sublist,
which lies in one class by Lemma~\ref{lem:classes}. Subtract a multiple
of that relation to eliminate one term, and proceed by induction on
the support. In each class division by the same $\tau^\nu$ preserves
the zero sum. Thus the lifted identity holds coefficient by coefficient.
This argument only requires the original relation to have coefficients
in $\Lf$.

Apply this observation to the expansion of \eqref{eq:circle}, putting
$\widehat U=\sum_{j=3}^m\widehat z_j$. We obtain
\begin{equation}\label{eq:formal}
 \widehat U\widehat U^*=(1+\widehat r)(1+\widehat r^{-1}).
\end{equation}
Every class of the $z_j$ that occurs gives a nonzero coefficient
of $\widehat U$. Otherwise the entries in that class give a nonempty
proper zero subsum after multiplication by $x_3$.

If $[r]\ne0$, a change of basis in the free abelian group gives
$\widehat r=\rho T_1^d$ for some $d\ge1$, with
$\rho\bar\rho=1$. Write $P=1+\rho T_1^d$. Its roots $\zeta$ in
$\Ff$ are simple and satisfy $(\zeta\bar\zeta)^d=1$.
In the ambient ultraproduct $\zeta\bar\zeta$ is represented by positive
real numbers almost everywhere. The only positive real $d$-th root
of unity is one, so $\zeta\bar\zeta=1$.
Consequently each factor $T_1-\zeta$ is associated to its own
conjugate reciprocal. The right side of \eqref{eq:formal} is
$\rho^{-1}T_1^{-d}P^2$. Unique factorization in the Laurent polynomial
ring forces every factor of $P$ to occur exactly once in $\widehat U$
and excludes all other nonunit factors. Hence
\[
 \widehat U=\gamma T^\nu(1+\rho T_1^d)
\]
for a nonzero scalar $\gamma\in\Ff$.

There are precisely two classes of the entries with indices $j\ge3$.
Evaluation at $T=\tau$ shows that their group sums, after division
by $x_3$, are $v$ and $rv$ for $v=\gamma\tau^\nu$. Their sum is
$-(1+r)x_2/x_3$. As $r\ne-1$, we get $v=-x_2/x_3$ and
$rv=-x_1/x_3$. This contradicts nondegeneracy. All these are
identities of classes of sequences, so any such fixed subsum would
vanish on a member of $\mathcal U$.

It follows that $[r]=0$. The right side of \eqref{eq:formal} is now
a nonzero scalar. Hence $\widehat U$ is a unit, necessarily a single
Laurent monomial. Its only class must be zero because $z_3=1$.
The argument includes rank zero, in which the conclusion is immediate.
\end{proof}

\subsection{A finite projective multiplication map}
\begin{lemma}\label{lem:finite}
Let $C$ be an algebraically closed field and $K'/C$ a field extension.
For nonzero finite-dimensional $C$-subspaces $V,W\subseteq K'$, let
$E$ be any finite-dimensional subspace containing
$\Span_C\{vw:v\in V,w\in W\}$. Multiplication induces a finite morphism
\[
 \Psi:\PP(V)\times\PP(W)\longrightarrow\PP(E),\qquad
 ([v],[w])\longmapsto[vw],
\]
where projective spaces parametrize lines. Put $d_V=\dim_C V-1$
and $d_W=\dim_C W-1$. Every geometric fiber of $\Psi$ has at most
\begin{equation}\label{eq:segredegree}
 \binom{d_V+d_W}{d_V}
\end{equation}
distinct points.
\end{lemma}
\begin{proof}
The multiplication coordinates are bilinear and have no common
projective zero over $C$ because $K'$ is a field. Since $C$ is
algebraically closed, their common zero locus is empty. They define
a morphism by sections of $\mathcal O(1,1)$.
In the Segre embedding \cite[Tag 01WD]{Stacks} these sections are
linear forms. The inverse image of each standard affine chart of
$\PP(E)$ is the intersection of the Segre image with the complement
of a hyperplane, or is empty. It is affine, so the morphism is affine.
It is also proper, since the source is projective and the target
separated. An affine proper morphism is finite
\cite[Tag 01WN]{Stacks}.

Write $\mu:V\otimes_C W\to E$ for multiplication and $S$ for the
Segre variety. Over any algebraically closed extension of $C$ the
fiber over a line $\ell$ in $E$ is $S\cap\PP(\mu^{-1}(\ell))$, since
the center of projection misses $S$. The Hilbert function of $S$ is
\[
 t\longmapsto \binom{t+d_V}{d_V}\binom{t+d_W}{d_W},
\]
since products of $t$ Segre coordinates span the forms of bidegree
$(t,t)$. Multiplying the leading coefficient by $(d_V+d_W)!$
gives the degree in \eqref{eq:segredegree}.

Intersect successively with hyperplanes defining the linear subspace.
At each step the sum of the degrees of the irreducible components
cannot increase. A component contained in the hyperplane persists.
For a positive-dimensional component cut properly, the degrees of
the components of the section, counted with multiplicity, sum to
its degree \cite[Ch.~I, Theorem~7.7]{Hartshorne}. A point outside
the hyperplane disappears. Since the final intersection is finite,
this bounds its number of distinct points, even for a special fiber.
\end{proof}

\begin{proof}[Proof of Theorem~\ref{thm:cover}]
By Lemma~\ref{lem:factor} write
\[
 z_j=b_j u_j,\qquad r=b u,\qquad
 b_j,b\in\Bf^\times,\quad u_j,u\in\Lf^\times,
 \qquad b_3=u_3=1.
\]
Put $V=\Span_\Cf\{b_j:j\ge3\}$ and
$W=\Span_\Cf\{b_j^{-1}:j\ge3\}$. If $\dim_\Cf V=1$, all $z_j$ are in
$\Lf$. By \eqref{eq:circle} the element $r$ is algebraic over $\Lf$,
hence in $\Lf$. Equation \eqref{eq:reconstruct} puts all $x_i/x_3$
in $\Lf$. Their pairwise ratios have height $o(H)$, contradicting
the lower bound in \eqref{eq:pool}. Thus $\dim_\Cf V\ge2$.

Let $E$ be the $\Cf$-span in $\Bf$ of all $b_i b_j^{-1}$ for
$i,j\ge3$ together with $1,b,b^{-1}$. The addition of these last
three elements makes the target large enough for both sides of the
circle identity. By Lemma~\ref{lem:classes}, scalar extension from $\Cf$ to
$\Lf$ identifies $V_{\Lf},W_{\Lf},E_{\Lf}$ with subspaces of $\Ff$.
Consequently
\[
 U=\sum_{j=3}^m b_j u_j\in V_{\Lf},\qquad
 U'=\sum_{j=3}^m b_j^{-1}u_j^{-1}\in W_{\Lf}
\]
are nonzero vectors, and the equality
\begin{equation}\label{eq:projectiveproduct}
 UU'=2+bu+b^{-1}u^{-1}
\end{equation}
holds as an equality in $E_{\Lf}$. Its right side gives a
$\Cf(u)$-rational projective point of $\PP(E)$.

Apply Lemma~\ref{lem:finite} over $\Cf$ and base change to $\Cf(u)$.
Let $M\subseteq\Lf$ be the field generated over $\Cf(u)$ by the
projective coordinate ratios of $[U]$ and $[U']$, using bases over
$\Cf$ and one nonzero denominator in each factor. These ratios
generate the residue field of the image of our $\Lf$-point in the
finite fiber over \eqref{eq:projectiveproduct}. Thus $M$ is finite
over $\Cf(u)$. In characteristic zero its degree equals the number
of embeddings over $\Cf(u)$ into an algebraic closure. Distinct
embeddings give distinct points of this same geometric fiber since
the coordinate ratios generate $M$. Both $V$ and $W$ are spanned
by $m-2$ elements. Thus
\begin{equation}\label{eq:jointdegree}
 [M:\Cf(u)]\le \binom{d_V+d_W}{d_V}
 \le \binom{2m-6}{m-3}=\Delta_m .
\end{equation}

Choose a nonscalar $\Cf$-linear projection $\Pi:V\to V$, for instance
onto one basis vector along the others. Set $c_j=\Pi(b_j)/b_j\in\Bf$.
They cannot all coincide. Indeed a common value $c$ would give
$\Pi(v)=cv$ on $V$ by linearity and spanning. Idempotence would
force $c^2=c$, making the projection zero or the identity. Put
\begin{equation}\label{eq:R}
 R_0=\frac{\sum_{j=3}^m c_j z_j}{\sum_{j=3}^m z_j}
      =\frac{\Pi_{\Lf}(U)}{U}.
\end{equation}
Dividing numerator and denominator by
one nonzero coordinate of $U$ shows that $R_0\in\Bf M$.
Since $\Bf(r)=\Bf(u)$, a basis of $M$ over $\Cf(u)$ spans the
compositum $\Bf M$ over $\Bf(r)$. Hence
\[
 [\Bf(r,R_0):\Bf(r)]\le [\Bf M:\Bf(r)]
 \le [M:\Cf(u)]\le\Delta_m .
\]

Take the minimal polynomial of $R_0$ over $\Bf(r)$. Write its
coefficients as rational expressions in $r$ with denominators nonzero
at $r$ and clear the denominators. This gives
\[
 Q(T,Y)=\sum_{\ell=0}^{D}q_\ell(T)Y^\ell\in\Bf[T,Y],
 \quad 1\le D\le\Delta_m,\quad Q(r,R_0)=0,\quad q_D(r)\ne0 .
\]
The nonvanishing is essential when $r$ is algebraic over $\Bf$ as well.

Represent the finitely many coefficients and the $c_j$ by sequences
depending only on $k$. Denote the specialized polynomial by $Q_k$.
For $\mathcal U_0$-almost every $k$ the $c_{j,k}$ are not all equal
and $Q_k$ has degree $D$ in $Y$. For these $k$ define $\mathcal V_k$
by \eqref{eq:polyfiber} with $Q_k$, taking the empty set when the leading coefficient vanishes
at $x_1/x_2$ or $x_1+x_2=0$. Each fiber has at most $D\le\Delta_m$
elements. On a member of $\mathcal U$ the
coefficients are not all equal, the leading coefficient is nonzero
and the equation holds. By \eqref{eq:R} and the zero sum we have
$\sum_{j=3}^m c_{j,k}x_j\in\mathcal V_k(x_1,x_2)$ on that member.
It is thus a small set in the sense of Section~\ref{sec:contrafamily}, a
contradiction. This proves the uniform finite covering assertion.
\end{proof}

\Needspace{10\baselineskip}
\begin{proof}[Proof of Theorem~\ref{thm:main}]
Fix an even $m\ge6$ and assume the bound at $m-2$. If $B_m(n)$
were unbounded, Lemmas~\ref{lem:localized} and~\ref{lem:selection} would give
the sets of primes required by Theorem~\ref{thm:cover} for each pair and
each value of $W$. The resulting uniform cover gives \eqref{eq:end},
contradicting $B_m(n)\to\infty$ along the chosen sequence.
The fourth moment bound starts the induction. The majorization in
Section~\ref{sec:local} extends the estimates to complex coefficients. For $p>2$ choose a finite even $m\ge p$ and use
$\norm{F_a}_p\le\norm{F_a}_m$ on Haar probability space.
For $1\le p\le2$ use Parseval and monotonicity.
\end{proof}

\subsection*{Acknowledgments}
We used AI tools, including GPT-6.3 Astra, in developing this work.

\end{document}